\documentclass{amsart}
\usepackage{amsthm, amsfonts, amssymb,latexsym, color}
\usepackage{graphicx, float}
\usepackage{comment}
\title{Point-Curve Incidences over Arbitrary Fields}
\newcommand{\F}{\mathbb{F}}

\usepackage{hyperref, cleveref}

\usepackage{amsmath}
\usepackage[a4paper, total={6in, 8in}]{geometry}
\newcommand{\p}{\mathbb{P}}

\newcommand{\Char}{\operatorname{char}}

\newtheorem{proposition}{Proposition}

\numberwithin{exercise}{subsection}
\newtheorem{lemma}{Lemma}
\newtheorem{definition}{Definition}
\newtheorem{theorem}{Theorem}
\newtheorem*{theorem*}{Theorem}

\author{Mehdi Makhul}
\address{Johann Radon Institute for Computational and Applied
Mathematics (RICAM), Austrian Academy of Sciences,
Altenberger Stra{\ss}e 69, 4040 Linz, Austria}
\email{mehdi.makhul@oeaw.ac.at}

\author{Audie Warren}
\address{Johann Radon Institute for Computational and Applied
Mathematics (RICAM), Austrian Academy of Sciences,
Altenberger Stra{\ss}e 69, 4040 Linz, Austria}
\email{audie.warren@oeaw.ac.at}

\begin{document}
\keywords{Incidences, Szemer\'edi--Trotter theorem, algebraic curves}
\subjclass[2020]{Primary 51B05; Secondary 11G20}
\begin{abstract}
Let $\F$ be an arbitrary field, let $P\subset\F^2$ be a finite set, and let $\mathcal C$ be a finite set of irreducible polynomials in two variables of fixed degree $d$, no two of which are scalar multiples of each other. We study the number of pairs $(p,f)\in P\times\mathcal C$ satisfying $f(p)=0$. Writing $N_d=\binom{d+2}{2}$, we prove that
\[
I(P,\mathcal C)
\ll_d
\bigl(|P||\mathcal C|\bigr)^{\frac{N_d-1}{N_d}}
+
|P|\,|\mathcal C|^{\frac{N_d-3}{N_d-2}}
+
|P|+|\mathcal C|
+
\frac{|P||\mathcal C|}{p},
\]
when $\Char(\F)=p>0$, with the final term omitted in characteristic zero. Our proof adapts and generalises the approach used by Mohammadi, Pham, and Warren~\cite{MPW} for conics and by Warren~\cite {Warren} for cubics, together with the recent Szemer\'edi--Trotter theorem over arbitrary fields by Lewko \cite{Lewko}.

As an application, we establish a Beck-type theorem over arbitrary fields, showing that either a positive proportion of the points lies in the zero set of an irreducible polynomial of degree at most $d$, or the point set determines many distinct irreducible polynomials of degree exactly $d$.
\end{abstract}
 \maketitle

\section{Introduction}

Let $\F$ be an arbitrary field. Given a finite set $P\subset \F^2$ of
points and a finite set $\mathcal{C}$ of polynomials
in $\F[x,y]$, the number of incidences between $P$ and $\mathcal{C}$ is
defined by
\[
I(P,\mathcal{C})
:=
\bigl|\{(p,f)\in P\times\mathcal{C}:f(p)=0\}\bigr|.
\]

In this paper, we study incidences between sets of points and fixed-degree polynomials over arbitrary fields - this follows on and further generalises the work of Mohammadi, Pham and Warren~\cite{MPW}, and  Warren~\cite{Warren}, who proved incidence results for sets of conics and cubics respectively. The proof of our main result fully generalises the proofs present in these two works, and further strengthens them via the usage of the remarkable Szemeredi-Trotter strength point line incidence result over arbitrary fields recently proved by Lewko \cite{Lewko}.

Let $d\ge 2$ be fixed, and set
\[
N_d=\binom{d+2}{2}.
\]
This is the dimension of the vector space of polynomials in two variables of
degree at most $d$. We can now state our main result.

\begin{theorem}\label{thm: main}
Let $\F$ be an arbitrary field and let $d\ge 2$ be fixed. Let
$P\subset \F^2$ be a finite set of points, and let $\mathcal{C}$ be a
finite set of irreducible polynomials of degree
$d$ over $\F$, no two of which are scalar multiples of each other. If $\Char(\F)=p>0$, we assume that $d < p$. We then have
\[
I(P,\mathcal{C})
\ll_d
\bigl(|P||\mathcal{C}|\bigr)^{\frac{N_d-1}{N_d}}
+
|P|\,|\mathcal{C}|^{\frac{N_d-3}{N_d-2}}
+
|\mathcal{C}|
+
\frac{|P||\mathcal{C}|}{p},
\]
where the final term is ignored if $\Char(\F) = 0$.
\end{theorem}

As an application of our incidence estimates, in Section~\ref{sec:beck} we establish a Beck-type theorem for polynomials over arbitrary fields. More precisely, for a fixed integer $d\geq 1$, assuming that $d<p-1$ in positive characteristic $p$, we show that either a positive proportion of the points of $P$ lie in the zero set of an irreducible polynomial of degree at most $d$, or $P$ determines
\[
\Omega_d\left(\min\{p,|P|\}^{N_d-1}\right)
\]
distinct irreducible polynomials of degree exactly $d$, up to scalar multiplication. In characteristic zero, the lower bound is instead $\Omega_d(|P|^{N_d-1})$. 

Throughout the rest of the paper, we assume that if $\Char(\F) >0$, then this characteristic is large with respect to the fixed degree $d$. The main input in our proof is the following result
of Lewko~\cite{Lewko}. 

\begin{theorem}[Lewko, \cite{Lewko}]\label{thm:Lewko}
    If $P\subset\F^2$ is a finite set of
points and $\mathcal{L}$ is a finite set of lines, then
\[
I(P,\mathcal{L})
\ll
\bigl(|P||\mathcal{L}|\bigr)^{2/3}
+
|P|+|\mathcal{L}|
+
\frac{|P||\mathcal{L}|}{p},
\]
where the final term is ignored if $\Char(\F) = 0$.
\end{theorem}

In fact, we will use the natural projective version of this theorem, which follows by fixing a line in $\mathbb P^2$ to be the `line at infinity' and treating the incidences on this line separately - we leave the details to the reader.

We will now give a brief overview of the proof. Firstly, each polynomial $f \in \F[x,y]$ of degree~$d$ corresponds to a point within $\F^{N_d}$, by simply taking coefficients. After projectivising, the polynomials from $\mathcal C$ correspond to points in $\mathbb P^{N_d-1}$, by taking equivalence up to scalar multiplication. Furthermore, given any point $q \in \F^2$, the set of equivalence classes of polynomials of degree at most $d$ which pass through $q$ corresponds to a hyperplane within $\mathbb P^{N_d-1}$ - indeed, the condition for a polynomial to vanish at a fixed point $q$ is linear in the coefficients of the polynomial. Further fixing an appropriate set $S$ of points in $P \subseteq \F^2$, the set of (classes of) polynomials which vanish at all points of $S$ form a copy of $\mathbb P^2$ within $\mathbb P^{N_d-1}$ - polynomials $f$ from $\mathcal C$ vanishing at all of $S$ have their corresponding point $[f]$ lying on this copy of $\mathbb P^2$. If a polynomial $f \in \mathcal C$ contains a further point $q \in P\setminus S$, there is (assuming some non-degeneracy) a corresponding line $\ell_q$ lying within $\mathbb P^2$ containing the point $[f]$ corresponding to the curve. This has reduced our problem to an incidence problem within $\mathbb P^2$, which we can solve using \Cref{thm:Lewko}. At this point standard incidence theory can be used to complete the proof.

\section{Proof of \Cref{thm: main}}

Let $V_d$ be the vector space of polynomials of degree at most $d$ with coefficients in $\F$. The dimension of $V_d$ (over $\F$) is $N_d$, and hence the projective space over $V_d$ has dimension $N_d-1$. In particular, $\p(V_d) \cong \p^{N_d-1}$. Given a non-zero polynomial $f \in \F[x,y]$ of degree at most $d$, we denote by $[f]$ both the equivalence class of $f$ under scalar multiplication, and also the corresponding point in $\p^{N_d-1}$ - it should be clear from context which notion we are using. For each $q\in \F^2$ we define the hyperplane
\[
H_q:=\left\{[f] \in \p^{N_d-1}: f(q)=0 \right\}.
\]
This is indeed a hyperplane, since the condition that $f(q)=0$ corresponds to a linear equation in the coefficients of $f$ - it is also well defined since if any polynomial $g \in [f]$ vanishes at $q$, then all polynomials in $[f]$ vanish at $q$. If $S \subset \F^2$, we write
\[
H_S:= \bigcap_{q\in S} H_q
\]
as the intersection of all these hyperplanes - this corresponds to the set of polynomials which vanish at all points of $S$. We now need to deal with the issue that there exist sets of points $S$ such that every polynomial which vanishes at all of $S$ \textit{also} vanishes at some other point $q \notin S$. This would mean that $H_{S \cup \{q\}} = H_S \cap H_q = H_S$, and that the dimension of $H_{S \cup \{q\}}$ is higher than it 'should' be generically. We will define a set of points $S$ be \textit{independent} if the dimension of $H_S$ is what it is expected to be.
\begin{definition}\label{def: linear condition}
Let $S\subset \F^2$ be a finite set of points. We say that $S$ is \textbf{independent} if we have
\[
\operatorname{codim}_{\p^{N_d-1}} \left(H_S\right)=|S|.
\]
Furthermore, we say that a point $q \in \F^2$ \textbf{fails to impose a new condition} on $S$ if $\dim(H_S) = \dim(H_{S \cup \{q\}})$.
\end{definition}

For clarity, we will explicitly state B\'{e}zout's theorem over arbitrary fields - we will use this repeatedly in the proof of \Cref{thm: main} - see for instance Fulton's book \cite{Fulton}. For a polynomial $f\in\F[x,y]$, we denote its zero set by
\[
Z(f):=\{q\in\F^2:f(q)=0\}.
\]
\begin{lemma}[B\'{e}zout]\label{lem:bezout}
Let $f,g \in \F[x,y]$ be non-zero polynomials with no common factor over $\F$. Then we have $$|\{p \in \F^2 : f(p) = g(p) =0\}| \leq \deg(f)\deg(g).$$
\end{lemma}

Our first lemma proves that, given a relatively large set of points $Q$ contained within the vanishing set of a polynomial $f$ of degree $d$, many subsets of $Q$ (of an appropriate size) are independent.

\begin{lemma}\label{lem: many linearly independent sets}
Let $f \in \F[x,y]$ be an irreducible degree~$d$ polynomial, and let $Q\subset Z(f)$ satisfy $|Q|\ge 2d^2$. Then there are $\Omega_d(|Q|^{N_d-3})$ subsets $S\subset Q$ of size $N_d-3$ which are independent.
\end{lemma}

\begin{proof}
Note that since $d \geq 2$, we have $N_d -3 < 2d^2 \leq |Q|$. Suppose that $A\subset Q$ has size $j<N_d-3$ and is independent. Then, by definition, we have $\dim (H_{A}) = N_d-j-1>2$. A point $q \in Q$ fails to impose a new condition on $A$ if for every $[g] \in H_A$, we have $g(q)=0$. Note that since $A \subseteq Q \subseteq Z(f)$, we certainly have $[f] \in H_A$. Pick any other fixed $[g] \neq [f]$ lying in $H_A$ - this is certainly possible since the dimension of $H_A$ is at least three. Since $f$ is irreducible of degree $d$ and $g \ne \lambda f$ has degree at most $d$, \Cref{lem:bezout} implies that 
$$|\{q \in \F^2 : g(q) = f(q) = 0\}| \leq d^2.$$
 
 Since any point which fails to impose a new condition on $A$ must lie within this set, at most $d^2$ points of $Q$ fail to impose a new condition - the set $A$ itself is contained within this set of at most $d^2$ points.  Therefore, there are at least $|Q|-d^2$ points of $Q$ which can be added to $A$ while preserving independence. Since $|Q|\ge 2d^2$, we have
\[
|Q|-d^2\ge \frac{|Q|}{2}.
\]
Therefore there are at least
\[
\left(\frac{|Q|}{2}\right)^{N_d-3}
\]
\textit{ordered} choices of $N_d-3$ points which are independent. Each subset of size $N_d-3$ is counted at most $(N_d-3)!$ times. Hence the number of such subsets is at least
\[
\frac{1}{(N_d-3)!}\left(\frac{|Q|}{2}\right)^{N_d-3}=\Omega_d\bigl(|Q|^{N_d-3}\bigr).
\]
\end{proof}
Let $S\subset P$ be an independent set of size $|S|=N_d-3$. Since $S$ is independent, we find that 
\[
\dim H_S = (N_d-1)-(N_d-3)=2.
\]
Therefore $H_S$ is itself isomorphic to the projective plane $\p^2$ over $\F$. Now, for each point $q \in \F^2$, the intersection 
\[
H_S \cap H_q
\]
is either a line within $H_S$, or we have $H_S \subset H_q$ and so $H_S \cap H_q = H_S$. We can therefore define the map
\begin{gather*}
\psi_S:\F^2\rightarrow
\{\text{lines within }H_S\}\cup\{H_S\}\\
q\mapsto H_q\cap H_S.
\end{gather*}
It is not too hard to see that this map satisfies, for each polynomial $f$ of degree at most $d$, and point $q \in \F^2$,
$$f \text{ vanishes on }S \cup \{q\} \iff [f] \in \psi_S(q).$$
Having defined the maps $\psi_S$, we will next define a certain subset of polynomials from $\mathcal C$. For $k\ge 2d^2$, define
\[
\mathcal{C}_k:=\left\{f \in \mathcal{C}: k\le |P\cap Z(f)|<2k\right\}.
\]
For an independent set $S\subseteq P$ of size $N_d-3$, we further define
\[
\mathcal{C}_{k,S}:=\left\{f\in\mathcal{C}_k:S\subset Z(f)
\right\}.
\] 
In words, $\mathcal C_{k,S}$ is the set of polynomials from $\mathcal C$ whose zero set contains $S$, and which contain between $k$ and $2k$ points of $P$.
\begin{lemma}\label{lm: fail to impose new condition}
Let $f \in \mathcal{C}_{k,S}$, where $S \subseteq P$ is an independent set of size~$N_d-3$. Then at most $d^2-N_d+3$ points of $(P \cap Z(f)) \setminus S$ do not impose a new condition on $S$.
\end{lemma}
\begin{proof}
The proof is the same as that of \Cref{lem: many linearly independent sets}. A point $q \in P\cap Z(f)$ fails to impose a new condition if for every class $[g] \in H_{S}$, we have $g(q) = 0$. But $f \in \mathcal C$ and is therefore irreducible, and by \Cref{lem:bezout} we have $|Z(f) \cap Z(g)| \leq d^2$ for any $[g] \in H_S$ with $[g] \neq [f]$. The set $S$ itself lies within this intersection, and so the number of points $q$ which fail to impose a new condition is at most $d^2 - N_d +3$.
\end{proof}
Now let $P_{k,S}$ be the set of points $p\in P\setminus S$ lying on some curve in $\mathcal{C}_{k,S}$ and imposing a new condition, that is,
$$P_{k,S} := \{ p \in P\setminus S :  \exists f \in \mathcal C_{k,S}, f(p)=0, S \cup \{p\} \text{ independent}\}. $$
 Thus, for every $p\in P_{k,S}$, the intersection
\[
\psi_S(p)=H_p\cap H_S
\]
is a line in $H_S\cong\mathbb{P}^2$.

\begin{lemma}\label{lm: restriction map}
Consider the restriction of $\psi_S$ to the set $P_{k,S}$. Then every line $\ell \subset H_S$ has at most $d^2-N_d+3$ preimages under this restricted map.
\end{lemma}

\begin{proof}
 Suppose that there exists a line $\ell\subset H_S$ such that there exist points $p_1,\dots,p_t\in P_{k,S}$ satisfying
\[
\psi_S(p_1)=\cdots=\psi_S(p_t)=\ell.
\]
Since $p_1\in P_{k,S}$, by the definition of $P_{k,S}$ there exists $f \in\mathcal{C}_{k,S}$ such that $Z(f)$ contains both $p_1$ and~$S$. Hence
\[
[f]\in H_{p_1}\cap H_S =\psi_S(p_1)=\ell.
\]
Likewise, for every $i=1,\dots,t$ we have
\[
\psi_S(p_i)=H_{p_i}\cap H_S=\ell.
\]
Since $[f] \in\ell$, it follows that $f(p_i)=0$ for each $i=1,\dots,t$. Now choose $[g]\in\ell\setminus\{[f]\}$. Since $[g] \in \ell = \psi_S(p_i)$ for each $i$, we have $g(p_i) = 0$ for each $i=1,...,t$. Therefore, we have
$$S \cup \{p_1,...,p_t\} \subseteq Z(f) \cap Z(g).$$
Since $f$ is irreducible of degree $d$ and $g$ has degree at most $d$ with $[g] \neq [f]$, \Cref{lem:bezout} yields $|Z(f) \cap Z(g)| \leq d^2$. Thus $t+|S|\le d^2$. Since $|S|=N_d-3$, we obtain
\[
t\le d^2-N_d+3.
\]
\end{proof}

\begin{proposition}\label{prop: rich curves} There exist constants $K_d,\widetilde c_d>0$ depending only on $d$, such that if $k \geq K_d$, and if $\Char(\F)=0$, then
\[
|\mathcal{C}_k| \ll_d \frac{|P|^{N_d-1}}{k^{N_d}} +\frac{|P|^{N_d-2}}{k^{N_d-2}}.
\]
If $\Char(\F)=p>0$, the same estimate holds under the additional assumption that
\[
k\geq \widetilde c_d \frac{|P|}{p}.
\]

\end{proposition}

\begin{proof}
We first bound $|\mathcal{C}_{k,S}|$ for any independent set $S \subseteq P$ of size $|S|=N_d-3$. Suppose that $f \in\mathcal{C}_{k,S}$. We then have
\[
|P\cap Z(f)|\ge k,
\]
and $N_d-3$ of these points belong to $S$. By Lemma~\ref{lm: fail to impose new condition}, at most $d^2-N_d+3$ points of $(P\cap Z(f))\setminus S$ fail to impose a new condition on $S$. Hence at least
\[
k-(N_d-3)-(d^2-N_d+3)=k-d^2
\]
points of $(P\cap Z(f))\setminus S$ impose a new condition and thus belong to $P_{k,S}$. For every such point $p$, the line $\psi_S(p)\subseteq H_S \cong \p^2$ contains $[f]$, since $p \in Z(f)$. By Lemma~\ref{lm: restriction map}, every line in $H_S$ has at most $d^2-N_d+3$ preimages within $P_{k,S}$ under $\psi_S$. Consequently, $[f] \in H_S$ is incident to at least
\[
\frac{k-d^2}{d^2-N_d+3}
\]
distinct lines of the form $\psi_S(p)$ with $p \in P_{k,S}$. Since $k$ is sufficiently large with respect to $d$ (say, in this step we restrict to $k \geq 2d^2$), we have \begin{equation}\label{eq: richness}
\frac{k-d^2}{d^2-N_d+3}\gg_d k.
\end{equation}
Hence for every $f\in\mathcal{C}_{k,S}$, the point $[f] \in H_S$ is incident to $\Omega_d (k)$ distinct lines of the form $\psi_S(p)$. Moreover, the total number of such distinct lines is at most $|P_{k,S}|\le |P|$. Defining $\mathcal L_S$ as the lines defined by $\psi_S(p)$ for $p \in P_{k,S}$, and identifying $\mathcal C_{k,S}$ with the corresponding set of points in $H_S$, we have
\[
k|\mathcal{C}_{k,S}| \ll_d I(\mathcal{C}_{k,S},\mathcal{L}_S).
\]
Applying Lewko's incidence bound~\cite{Lewko}, we obtain the inequality
\[
k|\mathcal{C}_{k,S}| \ll_d \bigl(|\mathcal{C}_{k,S}||\mathcal{L}_S|\bigr)^{2/3}
+|\mathcal{C}_{k,S}|+|\mathcal{L}_S|+\frac{|\mathcal{C}_{k,S}||\mathcal{L}_S|}{p},
\]
where the last term is omitted in characteristic zero. Since $|\mathcal{L}_S|\le |P|$, this gives
\[
k|\mathcal{C}_{k,S}|\ll_d\bigl(|\mathcal{C}_{k,S}||P|\bigr)^{2/3}+|\mathcal{C}_{k,S}|+|P|+\frac{|\mathcal{C}_{k,S}||P|}{p}.
\]
In positive characteristic, there exists a constant $\widetilde c_d>0$ depending only on $d$ such that if
\[
k\geq \widetilde c_d\frac{|P|}{p},
\]
then the last term can be absorbed into the left-hand side. Thus under this assumption we obtain, regardless of characteristic,
\[
k|\mathcal{C}_{k,S}|\ll_d\bigl(|\mathcal{C}_{k,S}||P|\bigr)^{2/3} +|\mathcal{C}_{k,S}|+|P|.
\]
For $k$ sufficiently large with respect to $d$, the term $|\mathcal{C}_{k,S}|$ can be absorbed into the left-hand side. Hence we have
\[
k|\mathcal{C}_{k,S}| \ll_d \bigl(|\mathcal{C}_{k,S}||P|\bigr)^{2/3}+|P|.
\]
Therefore we have that
\begin{equation}\label{eq: local rich}
|\mathcal{C}_{k,S}|\ll_d \frac{|P|^2}{k^3}+\frac{|P|}{k}.
\end{equation}

Having bounded $|\mathcal C_{k,S}|$, we aim to bound $|\mathcal C_k|$. For each $f \in \mathcal C_k$, we count the number of independent sets $S \subset P \cap Z(f)$. Applying \Cref{lem: many linearly independent sets} with $Q$ being the set of at least $k$ points lying in $P \cap Z(f)$, each such $f$ has $\Omega_d(k^{N_d-3})$ such independent sets. Therefore, we have
\begin{align*}
k^{N_d-3}|\mathcal{C}_k| &\ll_d \sum_{f \in \mathcal C_k} |\{S \subseteq (Z(f)\cap P): S \text{ independent}, \ |S| = N_d - 3\}| \\ & = \sum_{\substack{S\subset P\\
|S|=N_d-3\\
S\ {\rm independent}}} |\mathcal{C}_{k,S}|.    
\end{align*}
We can now upper bound this sum using \eqref{eq: local rich} and the trivial bound
\[
\binom{|P|}{N_d-3}\ll_d |P|^{N_d-3}.
\]
We then obtain
\[
k^{N_d-3}|\mathcal{C}_k|\ll_d |P|^{N_d-3}\left(\frac{|P|^2}{k^3}+\frac{|P|}{k} \right).
\]
Therefore,
\[
|\mathcal{C}_k|\ll_d\frac{|P|^{N_d-1}}{k^{N_d}}+\frac{|P|^{N_d-2}}{k^{N_d-2}}.
\]
This finishes the proof of \Cref{prop: rich curves}
\end{proof}

We can now use \Cref{prop: rich curves} to prove \Cref{thm: main}.

\begin{proof}[Proof of \Cref{thm: main}]
We begin by splitting the set $\mathcal C$ in two - let $\Delta > 0$ be a parameter to be chosen later, and consider the set of polynomials from $\mathcal C$ which are incident to at most $\Delta$ points of $P$. The set of all these polynomials contribute at most $\Delta |\mathcal C|$ incidences, and after dyadically decomposing the set of polynomials from $\mathcal C$ containing at least $\Delta$ points of $P$, we can write 
\[
I(P,\mathcal{C})\ll\Delta|\mathcal{C}|+\sum_{j\ge0}
2^j\Delta\,|\mathcal{C}_{2^j\Delta}|.
\]
By Proposition~\ref{prop: rich curves} we can upper bound the sets $\mathcal C_{2^j\Delta}$, keeping in mind that this requires the restriction $\Delta \gg_d \frac{|P|}{p}$, and also that $\Delta \gg_d 1$ (that is, $\Delta$ is sufficiently large with respect to $d$). We then have
\[
|\mathcal{C}_{2^j\Delta}|\ll_d\frac{|P|^{N_d-1}}{(2^j\Delta)^{N_d}}+
\frac{|P|^{N_d-2}}{(2^j\Delta)^{N_d-2}}.
\]
Therefore,
\begin{align*}
I(P,\mathcal{C})&\ll_d\Delta|\mathcal{C}|+
\sum_{j\ge0}2^j\Delta\left(\frac{|P|^{N_d-1}}{(2^j\Delta)^{N_d}}+
\frac{|P|^{N_d-2}}{(2^j\Delta)^{N_d-2}}\right)\\&\ll_d\Delta|\mathcal{C}|+
\frac{|P|^{N_d-1}}{\Delta^{N_d-1}}+\frac{|P|^{N_d-2}}{\Delta^{N_d-3}}.
\end{align*}
It is now time to choose the value of $\Delta$. Suppose first that $\Char(\F)=0$, and let $K_d$ be the constant from \Cref{prop: rich curves}. We then choose
\[
\Delta = \max\left\{K_d,\,|P|^{\frac{N_d-1}{N_d}}|\mathcal{C}|^{-\frac1{N_d}},\,|P|\,|\mathcal{C}|^{-\frac1{N_d-2}}\right\}.
\]
If the maximum is attained at $\Delta = K_d$, we find that $I(P,\mathcal C) \ll_d |\mathcal C|$. If the maximum is attained at the other two values, we obtain the first two terms of \Cref{thm: main}. Therefore in this case we have
\[
I(P,\mathcal{C})\ll_d\bigl(|P||\mathcal{C}|\bigr)^{\frac{N_d-1}{N_d}}+
|P|\,|\mathcal{C}|^{\frac{N_d-3}{N_d-2}}+|\mathcal{C}|.
\]
On the other hand, if we have $\Char(\F)=p>0$, we must be careful to make sure that \Cref{prop: rich curves} is valid - we do this by choosing
\[
\Delta = \max\left\{K_d,\,\widetilde c_d\frac{|P|}{p},\,|P|^{\frac{N_d-1}{N_d}}
|\mathcal{C}|^{-\frac1{N_d}},\, |P|\,|\mathcal{C}|^{-\frac1{N_d-2}}\right\}.
\]
where $\widetilde c_d$ is the constant from \Cref{prop: rich curves}.
With this choice we find an extra term of $\frac{|P||\mathcal{C}|}{p}$, giving 
\[
I(P,\mathcal{C}) \ll_d \bigl(|P||\mathcal{C}|\bigr)^{\frac{N_d-1}{N_d}}+ |P|\,|\mathcal{C}|^{\frac{N_d-3}{N_d-2}}+|\mathcal{C}|+ \frac{|P||\mathcal{C}|}{p}.
\]
This concludes the proof of \Cref{thm: main}.
\end{proof}

\section{A Beck-type theorem for polynomial zeros}\label{sec:beck}

In this section we prove a Beck-type theorem for sets of points in $\F^2$. We say that a point set~$P$ determines an irreducible polynomial $f$ of degree $d$ if there exists a subset $S\subseteq P$ of size $N_d-1$ such that $H_S=\{[f]\}$. 

\begin{theorem}\label{thm:beck-polynomials}
Let $\F$ be an arbitrary field, let $P\subseteq\F^2$ be a finite set of points, and fix an integer $d\geq1$. If $\operatorname{char}(\F)=p>0$, we further assume  that $d<p-1$. Then there exist constants $C_d,c_d>0$ depending only on $d$, such that at least one of the following holds.
\begin{itemize}
	\item There exists an irreducible polynomial $f\in\F[x,y]$ of degree at most $d$ such that~$|P\cap Z(f)|\geq c_d|P|$.
	\item The set $P$ determines at least $C_d\min\{p,|P|\}^{N_d-1}$ distinct irreducible polynomials of degree exactly $d$, up to scalar multiplication. In characteristic zero, the lower bound is instead~$C_d|P|^{N_d-1}$.
	\end{itemize}
\end{theorem}

\begin{proof}
Let $|P|=n$, and suppose that the first alternative of the theorem does not hold. In particular, every irreducible polynomial of degree at most $d$ vanishes on fewer than $c_dn$ points of $P$. Consequently, since every nonzero polynomial of degree at most $e\leq d$ has at most $e$ nonconstant irreducible factors, we have $|P\cap Z(h)|\leq ec_dn$ for every nonzero polynomial $h$ of degree at most $e$.

We first construct many ordered $(N_d-1)$-tuples of distinct points, each determining an irreducible polynomial of degree $d$ uniquely up to scalar multiplication. For $1\leq e\leq d$, let $V_e$ be the vector space of polynomials of degree at most $e$ in two variables over $\F$. Thus, $N_e=\dim V_e=\binom{e+2}{2}$. We construct an ordered tuple $p_1,\ldots,p_{N_d-1}$ inductively, requiring that, for every $1\leq e\leq d$, every subset of at most $N_e$ points imposes independent conditions on $V_e$.

Suppose that $p_1,\ldots,p_r$, with $0\leq r<N_d-1$, have already been chosen satisfying the required independence conditions. Fix $1\leq e\leq d$ and an  arbitrary subset $T\subseteq\{p_1,\ldots,p_r\}$ with $|T|<N_e$. By the induction hypothesis, the points of $T$ impose independent conditions on $V_e$. Hence, the vector space of polynomials in $V_e$ vanishing on $T$ has dimension $N_e-|T|\geq 1$. In particular, there exists a nonzero polynomial $h_{e,T}\in V_e$ vanishing on $T$.

If a point $q\in P$ fails to impose a new condition on  $T$ with respect to $V_e$, then every polynomial in $V_e$ vanishing on $T$ also vanishes at $q$. In particular,  $h_{e,T}(q)=0$. Thus, every such point belongs to  $P\cap Z(h_{e,T})$. By our non-concentration assumption and the fact that $h_{e,T}$ has degree at most $e$, we have~$|P\cap Z(h_{e,T})|\leq ec_dn$. Therefore, the total number of points of $P$ lying in the union of the zero sets of all such polynomials $h_{e,T}$ is at most
\[
\begin{aligned}
\sum_{e=1}^{d}
\sum_{\substack{T\subseteq\{p_1,\ldots,p_r\}\\
|T|<N_e}}
|P\cap Z(h_{e,T})| &\leq 2^r\sum_{e=1}^{d}ec_dn\\
&\leq 2^{N_d-2}\frac{d(d+1)}{2}c_dn.
\end{aligned}
\]
Since $d$ is fixed, choosing $c_d$ sufficiently small ensures that this quantity is at most $n/2$. Moreover, by taking $e=d$ and $T=\{p_1,\ldots,p_r\}$, we see that all previously chosen points are contained in this union. Consequently, there are at least $n/2$ choices for $p_{r+1}$ such that all the required independence conditions are preserved. Repeating this procedure, we obtain at least
\[
\left(\frac{n}{2}\right)^{N_d-1}=\Omega_d(n^{N_d-1})
\]
ordered tuples satisfying all the required independence conditions.

Let $I$ denote the set of all such ordered tuples defined above, and fix $S\in I$. Since $|S|=N_d-1$ and $S$ is independent with respect to $V_d$, we have $\dim H_S=(N_d-1)-|S|=0$. Thus, $H_S$ consists of a single projective point $[f]$, where $f$ is a nonzero polynomial of degree at most $d$. We first claim that $\deg(f)=d$. Indeed, if $\deg(f)<d$, then for any nonconstant linear polynomial $\ell$, the polynomial $\ell f$ has degree at most $d$ and vanishes on $S$. Since $[\ell f]\neq [f]$, this contradicts the fact that $H_S$ is a singleton. We next claim that $f$ is irreducible. Otherwise, write $f=gh$, where $\deg(g)=e$ and $\deg(h)=d-e$, with $1\leq e<d$. By the independence conditions imposed on $S$, the polynomial $g$ vanishes on at most $N_e-1$ points of $S$, and similarly, $h$ vanishes on at most $N_{d-e}-1$ points of $S$. Since $S\subseteq Z(f)=Z(g)\cup Z(h)$, we obtain
\[
\begin{aligned}
N_d-1
&=|S|\\
&\leq |S\cap Z(g)|+|S\cap Z(h)|\\
&\leq (N_e-1)+(N_{d-e}-1)\\
&=N_d-1-e(d-e)\\
&<N_d-1,
\end{aligned}
\]
a contradiction. Hence $f$ is irreducible. We have thus shown that each tuple $S\in I$ uniquely determines an irreducible polynomial of degree $d$, up to scalar multiplication. Let
\[
\mathcal{C}:=\{[f]: H_S=\{[f]\}\text{ for some }S\in I\}.
\]
For $d\geq 2$, let $K_d$ and $\widetilde c_d$ be the constants from Proposition~\ref{prop: rich curves}. When $d=1$, the same estimate, with $N_1=3$, follows directly from Theorem~\ref{thm:Lewko}, under the same restrictions on $k$, for suitable constants $K_1,\widetilde c_1>0$.

For a sufficiently large constant $D\geq 1$ depending only on $d$, define
\[
K:=D\max\left\{K_d,\widetilde c_d\frac{n}{p}\right\},
\]
where the term $\widetilde c_d n/p$ is omitted if 
$\operatorname{char}(\F)=0$. Then define
\[
\mathcal{C}_{\geq K}:=\{[f]\in\mathcal{C}:|P\cap Z(f)|\geq K\}.
\]
We partition $\mathcal{C}_{\geq K}$ into the dyadic subsets $\mathcal{C}_{2^iK}$, for $i\geq 0$, recalling that
\[
\mathcal{C}_k=\{[f]\in\mathcal{C}:k\leq |P\cap Z(f)|<2k\}.
\]
Let $I_{\geq K}$ and $I_k$ denote the sets of tuples in $I$ determining polynomial classes in $\mathcal{C}_{\geq K}$ and $\mathcal{C}_k$, respectively - that is, a tuple $S \in I$ lies in $I_{\geq K}$ iff the single $[f] \in H_S$ satisfies $|P \cap Z(f)| \geq K$, and similarly for $I_k$. Since each tuple in $I$ determines a unique polynomial class $[f]$, we have
\[
I_{\geq K}=\bigsqcup_{i\geq 0}I_{2^iK}.
\]
For $k=2^iK$, fix $[f]\in\mathcal{C}_k$. Any ordered tuple $S\in I$ determining $[f]$ consists of $N_d-1$ distinct points in $P\cap Z(f)$. Since $|P\cap Z(f)|<2k$, there are at most $|P\cap Z(f)|^{N_d-1}\leq (2k)^{N_d-1}$ such tuples. Summing over all polynomial classes in $\mathcal{C}_k$ and applying Proposition~\ref{prop: rich curves} (or Theorem~\ref{thm:Lewko} when $d=1$), we obtain
\[
\begin{aligned}
|I_k|
&\leq (2k)^{N_d-1}|\mathcal{C}_k|\\
&\ll_d k^{N_d-1}
\left(\frac{n^{N_d-1}}{k^{N_d}}+\frac{n^{N_d-2}}{k^{N_d-2}}\right)\\
&=\frac{n^{N_d-1}}{k}+kn^{N_d-2},
\end{aligned}
\]
where our choice of $K$ ensures that the required conditions on $k$ are satisfied. Since we assume that the first alternative of the theorem does not hold, each polynomial in $\mathcal{C}$ vanishes on fewer than $c_dn$ points of $P$. Therefore, summing over the dyadic values of $k$, we obtain
\[
\begin{aligned}
|I_{\geq K}|
&=\sum_{i\geq 0}|I_{2^iK}|\\
&\ll_d
\sum_{\substack{i\geq 0\\2^iK\leq c_dn}}
\left(\frac{n^{N_d-1}}{2^iK}+(2^iK)n^{N_d-2}
\right)\\
&\ll_d
\left(\frac{1}{K}+c_d\right)n^{N_d-1}.
\end{aligned}
\]
Recall that $|I|\geq \frac{n^{N_d-1}}{2^{N_d-1}}$. Hence, by choosing $D$ sufficiently large and $c_d$ sufficiently small, we ensure that~$|I_{\geq K}|\leq \frac{|I|}{2}$. Consequently,
\[
|I\setminus I_{\geq K}|
\geq \frac{|I|}{2}
\geq \frac{n^{N_d-1}}{2^{N_d}}
\gg_d n^{N_d-1}.
\]
Each tuple in $I\setminus I_{\geq K}$ determines an irreducible polynomial of degree $d$ that vanishes on fewer than $K$ points of $P$. Since each such polynomial can be determined by at most $K^{N_d-1}$ ordered tuples from $I$, we obtain
\[
|\mathcal{C}\setminus\mathcal{C}_{\geq K}|
\gg_d \frac{n^{N_d-1}}{K^{N_d-1}}.
\]
In positive characteristic, by the definition of $K$, we have
\[
\begin{aligned}
|\mathcal{C}\setminus\mathcal{C}_{\geq K}|
&\gg_d
\left(\frac{n}{\max\{1,n/p\}} \right)^{N_d-1}\\
&=\min\{n,p\}^{N_d-1}.
\end{aligned}
\]
In characteristic zero, we instead obtain
\[
|\mathcal{C}\setminus\mathcal{C}_{\geq K}| \gg_d n^{N_d-1}.
\]
Thus, the second alternative of the theorem holds, which completes the proof.
\end{proof}

\textbf{AI disclaimer}

The authors used AI to refine and check the proofs, however everything within the manuscript is human written and verified.

\textbf{Acknowledgements}

M.M is supported by the Austrian Science Fund (FWF): Erwin Schr\"{o}dinger Fellowship 10.55776/J4741. A.W is partially supported by Austrian Science Fund (FWF): 10.55776/PAT2559123.

\end{document}